\documentclass[journal]{IEEEtran}
\ifdefined\pdfminorversion\pdfminorversion=4\fi
\usepackage{amsmath,amssymb,amsthm,mathtools}
\usepackage{cite}
\usepackage{graphicx}
\usepackage{pgfplots}
\pgfplotsset{compat=1.18}
\usepackage[colorlinks=true,linkcolor=blue,citecolor=blue,urlcolor=blue]{hyperref}
\usepackage{microtype}
\newtheorem{theorem}{Theorem}

\newtheorem{proposition}{Proposition}
\newtheorem{corollary}{Corollary}
\theoremstyle{remark}
\newtheorem{remark}{Remark}
\newcommand{\one}{\mathbf 1}
\newcommand{\diag}{\operatorname{diag}}
\newcommand{\col}{\operatorname{col}}

\title{Exact Nonlinear Stability of Complementary Networks for Distributed Estimation and Optimization}
\author{Shengjun~Zhang, Heng~Zhang, Wenhao~Li, Tingyi~Liu
\thanks{This work was partially supported by the National Natural Science Foundation of China under grant 52307120 and the National Social Science Fund of China under grant 24CTJ010. (Corresponding author: Tingyi Liu.)}
\thanks{Shengjun~Zhang is with the School of Artificial Intelligence, Hubei University, Wuhan, China. {\ttfamily\small sj.zhang@hubu.edu.cn}.}
\thanks{Heng~Zhang is with the School of Electrical Engineering, Shanghai Jiao Tong University, Shanghai, China. {\ttfamily\small zhangheng\_sjtu@sjtu.edu.cn}.}
\thanks{Wenhao~Li is with the Shenzhen Institute of Artificial Intelligence and Robotics for Society (AIRS), Shenzhen, Guangdong, China, and the School of Science and Engineering, The Chinese University of Hong Kong, Shenzhen (CUHK-Shenzhen), Shenzhen, Guangdong, China. {\ttfamily\small wenhaoli1@link.cuhk.edu.cn}.}
\thanks{Tingyi~Liu is with the School of Economics and Management, Wuhan University, Wuhan, China. {\ttfamily\small tingyiL@whu.edu.cn}.}}
\date{}
\hypersetup{pdftitle={Exact Nonlinear Stability of Complementary Networks for Distributed Estimation and Optimization}}
\hypersetup{pdfauthor={Shengjun Zhang, Heng Zhang, Wenhao Li, Tingyi Liu}}
\begin{document}\maketitle
\begin{abstract}
We study networks whose nodes use a fixed shared nonexpansive feedback
map. Under explicit structural and row-sum conditions, the linear
stability boundary exactly characterizes global exponential stability
uniformly over all such maps. A common Lyapunov energy sums two consecutive
weighted squared norms. For irreducible coupling, compatibility with
Perron scaling removes the row-sum condition. Applications give sharp
coupling and stepsize bounds for distributed range estimation and
complementary nonconvex optimization.
\end{abstract}
\begin{IEEEkeywords}
Absolute stability, distributed optimization, Lyapunov functions,
nonlinear networks, repeated nonlinearities, distributed estimation.
\end{IEEEkeywords}

\section{Introduction}

Two sensing processors can each have a wrong localization solution,
while their combined measurements determine one target. For an unknown
position $\theta$, squared ranges $q_\pm=(\theta\pm a)^2$ to anchors
$\mp a$, where $a>0$, give locally transformed data
\[
 \begin{aligned}
 d_+&=q_+-a^2=2a\theta+\theta^2,\\
 d_-&=a^2-q_-=2a\theta-\theta^2.
 \end{aligned}
\]
The nonlinear term has opposite signs. Each range can admit a
reflected solution, whereas the pair identifies the target through
$d_++d_-=4a\theta$. For a distributed range observer
\cite{beck2008source,zhang2018event} that retains local data and
exchanges estimates, how much coupling removes the wrong solutions,
and which stepsizes guarantee convergence from arbitrary estimates?

We study the shared-feedback structure behind this geometry. Every
node evaluates the same fixed nonexpansive vector map. Linear
feedback gives a necessary gain condition, but nonlinear evaluations
occur at points changed by earlier updates. Which network structures
make the linear condition sufficient for the entire shared-map class?

Identical linear boundaries alone do not answer this question.
Section~II constructs two similar nonnegative two-node couplings
with identical stable spectra for every shared linear feedback.
One is stable for the entire nonlinear class, while the other
admits a smooth bounded monotone map with three attracting
equilibria. The distinction concerns where the shared function
is evaluated; nonlinear analysis must retain more than linear spectra.

Integral quadratic constraints (IQCs) support nonlinear stability
\cite{megretski1997iqc,seiler2015dissipation} and optimization analysis
\cite{lessard2016iqcopt}. Repeated-map and difference constraints
preserve cross-query information
\cite{zames1968slope,damato2001repeated,mancera2005mimo,shaiju2008repeated};
dynamic multipliers and quadratic descriptions extend these tools
\cite{fetzer2017discrete,pauli2021acausal,fazlyab2022qc}.
Semidefinite tests cover Lyapunov construction
\cite{taylor2018lyapunov} and distributed algorithms
\cite{sundararajan2020analysis}; finite-step and generalized Lurie
energies allow history-based analysis
\cite{ahmadi2008nonmonotonic,geiselhart2014finite,drummond2023generalised}.
Linear worst cases need not decide absolute stability
\cite{seiler2021periodic}. Kharitenko and Scherer
\cite{kharitenko2024exactness} prove exactness for a lifted slope
class. Here a classical query contraction form
\cite{beurling1958dirichlet} is evaluated analytically to obtain
an exact gain law for arbitrary shared nonexpansive vector maps.

The main theorem identifies when identity feedback determines global
exponential stability of the entire fixed shared-map class. Its
assumptions are nonnegative self-adjoint coupling, orthogonal
anticommutation, and an explicit row-sum bound. A common Lyapunov
energy is the sum of two consecutive weighted squared norms.
A second theorem removes the row-sum bound for irreducible coupling
under Perron-scale compatibility, including positively homogeneous
maps. Counterexamples distinguish linear spectra, Perron-level
balance, and descent of this energy family. The gain law gives sharp
conditions for complementary nonconvex costs with consistent data
and for range estimation uniformly over a known target ball.

\section{Network model and a nonlinear obstruction}

We use $\col$ for vertical stacking, $\diag$ for a diagonal matrix,
and $\otimes$ for the Kronecker product. The symbols $I_d$,
$\one_d$, and $e_j$ denote the identity, all-ones vector, and
$j$th coordinate vector in the indicated dimension; subscripts
are omitted when clear. Unadorned norms are Euclidean vector or
induced matrix norms; $\rho_{\rm sp}(M)$ is the spectral radius.
The notation $M\succeq0$ ($M\succ0$) means positive semidefinite
(definite), and $\operatorname{Lip}(F)$ is the least global
Lipschitz constant of $F$.
The superscript $+$ denotes one update.

\subsection{Shared feedback and the coupling operators}

Let $n,p\ge1$ be integers and $u=\col(u_1,\ldots,u_n)$,
where $u_i\in\mathbb R^p$.
Fix positive weights $\pi_i$ with $\sum_i\pi_i=1$ and write
$\Pi=\diag(\pi_i)$. Define
\[
 \langle u,v\rangle_\pi=\sum_i\pi_i u_i^{\mathsf T}v_i,
 \qquad \|u\|_\pi^2=\langle u,u\rangle_\pi.
\]
Node matrices act by tensoring with $I_p$. Their induced norm in
this metric is denoted by $\|\cdot\|_\pi$.
Consider a nonzero, entrywise nonnegative matrix $A$ and a node
matrix $S$ satisfying
\begin{equation}
 \begin{aligned}
 \Pi A&=A^{\mathsf T}\Pi,&
 S^2&=I,\\
 S^{\mathsf T}\Pi&=\Pi S,&
 AS+SA&=0.
 \end{aligned}
 \label{eq:jas-operator-structure}
\end{equation}
Thus $A$ is self-adjoint, and $S$ is a self-adjoint isometry.
A node coloring $S=\diag(\chi_i)$, $\chi_i\in\{-1,1\}$, is the
local-feedback case; a general $S$ also permits linear mixing of
the queried outputs.

One fixed map $F:\mathbb R^p\to\mathbb R^p$ satisfies
\begin{equation}
 F(0)=0,\qquad
 \|F(x)-F(y)\|\le\|x-y\|\quad\text{for all }x,y.
 \label{eq:tn-map-class}
\end{equation}
Write $\mathcal F(u)=\col(F(u_i))_i$. The same map is used by every
node at every iteration. For $\delta\in\mathbb R$ and $\nu>0$, study
\begin{equation}
 u^{k+1}=T_F(u^k):=-\delta u^k+Au^k-\nu S\mathcal F(u^k).
 \label{eq:jas-dynamics}
\end{equation}
The quantities
\begin{equation}
 \alpha=\|A\|_\pi,\qquad
 m=\max_i\sum_j A_{ij},\qquad
 r_A=\sqrt{\alpha^2+\nu^2}
 \label{eq:jas-size-parameters}
\end{equation}
separate the spectral size from the maximum row sum. For fixed
operators and gains, uniform global exponential stability means
that there exist $C\ge1$ and $\rho\in(0,1)$, independent of
$F$, $p$, and $u^0$, such that
\begin{equation}
 \|u^k\|_\pi\le C\rho^k\|u^0\|_\pi\quad(k\ge0).
 \label{eq:tn-uniform-linear-bound}
\end{equation}
This is a global R-linear rate for algorithmic iterates. For a fixed
graph it also holds in Euclidean coordinates, with a metric-dependent
prefactor.

\subsection{The linear necessary condition}

For $F(x)=\eta x$, $|\eta|\le1$, anticommutation gives
\[
 (A-\nu\eta S)^2=A^2+\nu^2\eta^2I.
\]
By positivity and self-adjointness, the spectral radius of $A$
equals $\alpha>0$. Choose a Perron vector $h$ with $Ah=\alpha h$.
Then $A(Sh)=-\alpha Sh$, and $h,Sh$ are orthogonal. On their
span, $A-\nu\eta S$ has eigenvalues
$\pm\sqrt{\alpha^2+\nu^2\eta^2}$.
Consequently $F(x)=x$ gives
\begin{equation}
 \rho_{\rm sp}(-\delta I+A-\nu S)=|\delta|+r_A.
 \label{eq:jas-linear-obstruction}
\end{equation}
The condition $|\delta|+r_A<1$ is therefore necessary for the
whole nonlinear class. The lifted map $\mathcal F$ need not commute with $A$
or $S$, so this square identity does not describe its two updates.

\subsection{Equal linear margins and three attracting equilibria}

For $S=\diag(1,-1)$, consider the couplings
\begin{equation}
 A_0=\sqrt{\tfrac35}\begin{pmatrix}0&1\\1&0\end{pmatrix},
 \qquad
 A_1=\begin{pmatrix}0&3\\1/5&0\end{pmatrix}.
 \label{eq:jas-motivating-pair}
\end{equation}

\begin{proposition}
\label{prop:jas-isospectral-obstruction}
Let $A_0,A_1$ be the two-node couplings displayed above,
$S=\diag(1,-1)$, $\delta=0$, and $\nu=3/5$.
For every fixed shared linear map $F(x)=Kx$ with $\|K\|\le1$,
both networks are uniformly exponentially stable.
There exists a bounded, odd, monotone, smooth 1-Lipschitz scalar map
for which the $A_1$ network has the three strictly locally attracting
equilibria
\[
 0,\qquad (1,1/2)^{\mathsf T},\qquad -(1,1/2)^{\mathsf T}.
\]
The $A_0$ network is globally exponentially stable for every fixed
shared map with $F(0)=0$ and $\operatorname{Lip}(F)\le1$.
\end{proposition}
\begin{proof}
The metrics are $\Pi_0=I_2/2$ and $\Pi_1=\diag(1,15)/16$, with weight vectors $\pi_0,\pi_1$ given by their diagonals.
Both couplings satisfy \eqref{eq:jas-operator-structure}, and
$A_j^2=(3/5)I_2$. For $M_j=A_j\otimes I_p-\nu S\otimes K$,
\[
 M_j^2=\tfrac35 I+\tfrac9{25}I_2\otimes K^2,
 \qquad \|M_j^2\|_{\pi_j}\le\tfrac{24}{25}<1.
\]
This proves uniform linear stability, including nonsymmetric $K$.
For the nonlinear example, first define an odd scalar function
by its values for $t\ge0$:
\begin{equation}
 f(t)=\begin{cases}
 t,&0\le t\le3/5,\\
 3/5,&3/5\le t\le23/30,\\
 t-1/6,&23/30\le t\le2,\\
 11/6,&t\ge2.
 \end{cases}
 \label{eq:jas-monotone-counter-map}
\end{equation}
It is bounded, monotone, and 1-Lipschitz. Since $f(1)=5/6$
and $f(1/2)=1/2$, direct substitution gives the three equilibria.
The function has derivative one near all queried values
$0,\pm1/2,\pm1$. Each local Jacobian is
$J=A_1-(3/5)S$, with $J^2=(24/25)I_2$, so all three equilibria
are locally attracting.

Convolve $f$ with a nonnegative even $C^\infty$ unit-mass kernel
of support radius less than $1/10$. Oddness, monotonicity,
boundedness, and the Lipschitz bound are preserved. The queried
values lie in affine neighborhoods larger than the kernel support;
zero first moment preserves their values and derivatives exactly.
The smoothed function therefore has the same equilibria and
Jacobians. For $A_0$, the maximum row sum and spectral norm are
both $\sqrt{3/5}$. Theorem~\ref{thm:jas-exact} below applies since
$\sqrt{3/5+9/25}=\sqrt{24/25}<1$.
\end{proof}

\begin{remark}
\label{rem:jas-row-sum-role}
For $D=\diag(\sqrt{15},1)$, $A_1=DA_0D^{-1}$.
Changing $u=Dv$ gives nonexpansive maps
$F_1(v)=F(\sqrt{15}\,v)/\sqrt{15}$ and $F_2(v)=F(v)$
that generally differ. Thus linear similarity need not preserve
the shared map. For $A_1$,
$\alpha_1:=\|A_1\|_{\pi_1}=\sqrt{3/5}$ and
$m_1:=\max_i\sum_j(A_1)_{ij}=3$, so
$\alpha_1^2+\nu^2=24/25<1$, yet a smooth shared nonexpansive map
produces nonzero attracting equilibria. Hence the row-sum assumption
$|\delta|+m<1$ in Theorem~\ref{thm:jas-exact} cannot be dropped
for the full operator family. Theorem~\ref{thm:v3-scale-exact}
removes it under scale compatibility.
\end{remark}

\section{Exact stability and structural limits}

\subsection{A positive-coupling stability theorem}

\begin{theorem}
\label{thm:jas-exact}
Let $A\ne0$ be entrywise nonnegative and $\Pi$ positive diagonal,
with $\Pi A=A^{\mathsf T}\Pi$, $S^2=I$,
$S^{\mathsf T}\Pi=\Pi S$, and $AS+SA=0$.
Put $\alpha=\|A\|_\pi$ and $m=\max_i\sum_jA_{ij}$.
Fix $\delta\in\mathbb R$, $\nu>0$, and assume
\begin{equation}
 |\delta|+m<1.
 \label{eq:jas-row-sum-bound}
\end{equation}
Then the iteration \eqref{eq:jas-dynamics} is uniformly globally
exponentially stable over all fixed shared maps with $F(0)=0$ and
$\operatorname{Lip}(F)\le1$ if and only if
\begin{equation}
 |\delta|+\sqrt{\alpha^2+\nu^2}<1.
 \label{eq:jas-exact-region}
\end{equation}
Under this strict inequality, there is $\varepsilon\in(0,1/2]$,
depending only on $\delta,\nu,\alpha,m$, such that every actual
triple $y=T_F(x)$, $z=T_F(y)$ satisfies
\begin{equation}
 \begin{aligned}
 \|x\|_\pi^2-\|z\|_\pi^2
 \ge\varepsilon(\|x\|_\pi^2+\|y\|_\pi^2+\|z\|_\pi^2).
 \end{aligned}
 \label{eq:tn-two-step-decrease}
\end{equation}
Consequently,
\begin{equation}
 \begin{aligned}
 E_k&=\|u^{k-1}\|_\pi^2+\|u^k\|_\pi^2,\\
 E_{k+1}&\le(1-\varepsilon)E_k\quad(k\ge1).
 \end{aligned}
 \label{eq:tn-history-energy}
\end{equation}
If $|\delta|+\sqrt{\alpha^2+\nu^2}\ge1$, the fixed map $F(x)=x$
has a nondecaying orbit; if $|\delta|+\sqrt{\alpha^2+\nu^2}>1$,
it has a divergent orbit.
\end{theorem}

The proof compares distances between cross-node queries at two
successive updates of the same map. Anticommutation converts these
relations into two-step norm decay. The modal calculation below
checks the resulting $3\times3$ quadratic forms.

\begin{proof}
Necessity follows from \eqref{eq:jas-linear-obstruction}.
For sufficiency, put
\[
 \sigma=\max\{m,r_A\}<1-|\delta|,\qquad L=-\delta I+A.
\]
We construct a nonnegative query expression and then evaluate its
residual on two consecutive updates.

For lists $x,y$ and outputs $e=\mathcal F(x)$, $f=\mathcal F(y)$,
define
\begin{equation}
 \begin{aligned}
 R_\sigma={}&\sigma(\|x\|_\pi^2+\|y\|_\pi^2
                         -\|e\|_\pi^2-\|f\|_\pi^2)\\
 &-2\langle x,Ay\rangle_\pi+2\langle e,Af\rangle_\pi.
 \end{aligned}
 \label{eq:jas-dirichlet-supply}
\end{equation}
To prove $R_\sigma\ge0$, let $d_i=\sum_jA_{ij}$ and
$w_{ij}=\pi_iA_{ij}=w_{ji}$. The input quadratic form has the
distance representation
\begin{equation}
 \begin{aligned}
 &\sigma(\|x\|_\pi^2+\|y\|_\pi^2)-2\langle x,Ay\rangle_\pi\\
 &\quad=\sum_{i,j}w_{ij}\|x_i-y_j\|^2\\
 &\qquad+\sum_i\pi_i(\sigma-d_i)(\|x_i\|^2+\|y_i\|^2).
 \end{aligned}
 \label{eq:jas-distance-representation}
\end{equation}
Subtract the corresponding output expression. Each difference is
nonnegative by \eqref{eq:tn-map-class}, since $w_{ij}\ge0$ and
$\sigma\ge d_i$. This is an instance of the classical Dirichlet
contraction form \cite{beurling1958dirichlet}; the same-map
cross-node distances are essential.

On an actual triple, set $v=Lx-y$ and $w=Ly-z$. Then
$e=Sv/\nu$, $f=Sw/\nu$, and \eqref{eq:jas-operator-structure} gives
\begin{equation}
 \langle e,Af\rangle_\pi
       =-\nu^{-2}\langle v,Aw\rangle_\pi.
 \label{eq:jas-residual-sign}
\end{equation}
This substitution requires the isometry of $S$ and $SAS=-A$;
it imposes no equivariance condition on $F$.

Choose a $\pi$-orthonormal eigenbasis $v_\ell$ of $A$, with
eigenvalues $\kappa_\ell$ and $1\le\ell\le n$.
Write $\widehat x_\ell=\sum_i\pi_i(v_\ell)_i x_i$, and similarly
for $y,z$. For $\kappa\in[-\alpha,\alpha]$, put $t=\delta-\kappa$ and define
\begin{align*}
 H_\kappa&=\begin{pmatrix}-t&-1&0\\0&-t&-1\end{pmatrix},\\
 B_\kappa&=\begin{pmatrix}\sigma&\kappa\\\kappa&\sigma\end{pmatrix},\qquad
 D_\kappa=\begin{pmatrix}1-\sigma&\kappa&0\\
                         \kappa&-\sigma&0\\0&0&-1\end{pmatrix},\\
 K_\kappa&=H_\kappa^{\mathsf T}B_\kappa H_\kappa,\qquad
 Z_\kappa(\tau)=D_\kappa+\tau^{-1}K_\kappa\quad(\tau>0).
\end{align*}
Here $B_\kappa\succ0$ because $\sigma\ge r_A>\alpha$.
For $1\le j\le p$, define
$\xi_{\ell j}=\col((\widehat x_\ell)_j,(\widehat y_\ell)_j,
(\widehat z_\ell)_j)$. Direct expansion yields
\begin{equation}
 \begin{aligned}
 \|x\|_\pi^2-\|z\|_\pi^2-R_\sigma
 =\sum_{\ell,j}\xi_{\ell j}^{\mathsf T}
                       Z_{\kappa_\ell}(\nu^2)\xi_{\ell j}.
 \end{aligned}
 \label{eq:jas-modal-identity}
\end{equation}
Let $w_\kappa=\sigma^2-\kappa^2\ge\nu^2>0$.
The three trailing principal minors of $Z_\kappa(w_\kappa)$ are
\begin{align}
 \Delta_1={}&\frac{\sigma-w_\kappa}{w_\kappa},\nonumber\\
 \Delta_2={}&\frac{(1-\sigma)(1-\sigma^2+2\kappa^2-2\kappa\delta)
                             -\sigma\delta^2}{w_\kappa},\nonumber\\
 \Delta_3={}&\frac{[(1-\sigma)^2-\delta^2]
                  [(2\kappa-\delta)^2+1-\sigma^2]}{w_\kappa}.
 \label{eq:jas-modal-minors}
\end{align}
The first and third are positive. With $c=|\kappa|$, the numerator
of $\Delta_2$ is at least
\[
 \frac{1-\sigma}{2}
  [1-\sigma^2+(2c-(1-\sigma))^2]>0,
\]
using $|\delta|<1-\sigma$ and $-2\kappa\delta\ge-2c|\delta|$.
Thus $Z_\kappa(w_\kappa)\succ0$. Since $K_\kappa\succeq0$,
\[
 Z_\kappa(\nu^2)
 =Z_\kappa(w_\kappa)
    +\frac{w_\kappa-\nu^2}{\nu^2w_\kappa}K_\kappa\succ0.
\]
Continuity on $[-\alpha,\alpha]$ gives a common positive minimum
eigenvalue. Taking its minimum with $1/2$ gives $\varepsilon$ in
\eqref{eq:tn-two-step-decrease}; shifting consecutive terms proves
\eqref{eq:tn-history-energy}.

The same estimate gives a direct two-step factor
\begin{equation}
 \|T_F^2u\|_\pi\le\vartheta\|u\|_\pi,
 \qquad \vartheta=\sqrt{\frac{1-\varepsilon}{1+\varepsilon}}<1.
 \label{eq:jas-two-step-factor}
\end{equation}
Also $\|T_Fu\|_\pi\le q\|u\|_\pi$, where
$q=|\delta|+\alpha+\nu$. Hence
\eqref{eq:tn-uniform-linear-bound} follows with
$\rho=\sqrt\vartheta$ and $C=\max\{1,q/\rho\}$.
All constants depend only on $\delta,\nu,\alpha,m$.
\end{proof}

For additive errors $u^{k+1}=T_Fu^k+w^k$, the same constants give
\begin{equation}
 \begin{aligned}
 \|u^{k+2}\|_\pi\le{}&\vartheta\|u^k\|_\pi
           +q\|w^k\|_\pi+\|w^{k+1}\|_\pi .
 \end{aligned}
 \label{eq:jas-additive-error-bound}
\end{equation}
Indeed, compare the second perturbed update with $T_F^2u^k$ and
use the $q$-Lipschitz bound of $T_F$.
The finite-step input-to-state argument
\cite{geiselhart2016finiteiss} then yields
\[
 \limsup_k\|u^k\|_\pi
 \le\frac{q+1}{1-\vartheta}\limsup_k\|w^k\|_\pi
\]
for bounded errors, and convergence to zero when the errors vanish.

\subsection{Perron-scale compatibility removes the row-sum bound}

\begin{theorem}
\label{thm:v3-scale-exact}
Let $A\ne0$ be irreducible and entrywise nonnegative, $\Pi$ positive
diagonal, $\Pi A=A^{\mathsf T}\Pi$, $S^2=I$,
$S^{\mathsf T}\Pi=\Pi S$, and $AS+SA=0$.
Set $\alpha=\|A\|_\pi$ and choose $Ah=\alpha h$, $h>0$, with
$\max_i h_i=1$. Fix $\delta\in\mathbb R$ and $\nu>0$.
Consider all fixed shared maps with $F(0)=0$,
$\operatorname{Lip}(F)\le1$, and the Perron-scale compatibility
property
\begin{equation}
 F(h_i z)=h_iF(z)\quad\text{for every }i\text{ and }z\in\mathbb R^p.
 \label{eq:v3-perron-scale}
\end{equation}
The iteration \eqref{eq:jas-dynamics} is uniformly globally
exponentially stable over this class if and only if
$|\delta|+\sqrt{\alpha^2+\nu^2}<1$.
In this region, the energy
$E_k=\|u^{k-1}\|_\pi^2+\|u^k\|_\pi^2$ satisfies
$E_{k+1}\le(1-\varepsilon)E_k$ for some $\varepsilon\in(0,1/2]$,
with constants depending only on $\delta,\nu,\alpha$.
No bound on the maximum row sum is required.
\end{theorem}
\begin{proof}
Use the classical Perron normalization \cite{seneta2006nonnegative}:
\[
 \begin{aligned}
 D&=\diag(h_i),& P&=\alpha^{-1}D^{-1}AD,\\
 Z&=\sum_i\pi_i h_i^2,& \bar\pi_i&=\pi_i h_i^2/Z.
 \end{aligned}
\]
With $\bar\Pi=\diag(\bar\pi_i)$ and $\bar S=D^{-1}SD$,
$P$ is row stochastic and $\bar\Pi P=P^{\mathsf T}\bar\Pi$.
Also $\bar S^2=I$, $\bar S^{\mathsf T}\bar\Pi=\bar\Pi\bar S$,
and $P\bar S+\bar SP=0$. Compatibility gives
$D^{-1}\mathcal F(Dv)=\mathcal F(v)$, so $v=D^{-1}u$ obeys
$v^+=-\delta v+\alpha Pv-\nu\bar S\mathcal F(v)$.
The coupling $\alpha P$ has norm and maximum row sum $\alpha$.
Thus \eqref{eq:jas-exact-region} implies its row bound and
Theorem~\ref{thm:jas-exact} applies. Since
$\|v\|_{\bar\pi}^2=\|u\|_\pi^2/Z$, all norm and history bounds
pull back with the same constants. The identity map is compatible
and gives necessity.
\end{proof}

\begin{remark}
\label{rem:class-gains-and-scale}
The gain inequalities in Theorems~\ref{thm:jas-exact}
and~\ref{thm:v3-scale-exact} are exact for their declared map classes:
the identity map gives necessity, while $F\equiv0$ needs only
$|\delta|+\alpha<1$. Scale compatibility is sufficient for removing
the row bound, not necessary for individual convergence. Positively
1-homogeneous nonexpansive maps, $F(tz)=tF(z)$ for $t\ge0$, satisfy it;
this recovers stability of $A_1$ at the gains of Proposition~\ref{prop:jas-isospectral-obstruction}.
\end{remark}

\subsection{Stochastic bipartite networks and the role of history}

Let $\mathcal A=\mathcal A^{\mathsf T}\ge0$ be the adjacency of a
connected weighted bipartite graph. Choose
$\chi_i\in\{-1,1\}$ with $\chi_i=-\chi_j$ whenever
$\mathcal A_{ij}>0$, and put $\chi=\col(\chi_i)$.
Define
\[
 P_{ij}=\frac{\mathcal A_{ij}}{\sum_\ell\mathcal A_{i\ell}},\quad
 \pi_i=\frac{\sum_j\mathcal A_{ij}}{\sum_{i,j}\mathcal A_{ij}},
 \quad S=\diag(\chi_i).
\]
Then $\Pi P=P^{\mathsf T}\Pi$, $P\one=\one$, $SPS=-P$,
and $\|P\|_\pi=1$. The last equality follows from Jensen's
inequality and stationarity, with equality on $\one$.
Moreover $P\chi=-\chi$ and $\sum_i\pi_i\chi_i=0$.

\begin{corollary}
\label{cor:jas-markov}
Let $P$ be the row-normalized adjacency of a fixed connected weighted
undirected bipartite graph, with stationary weights $\pi$ and coloring
$S=\diag(\chi_i)$. For $\delta\in\mathbb R$ and $b,\nu>0$, consider
\begin{equation}
 u^{k+1}=-\delta u^k+bPu^k-\nu S\mathcal F(u^k).
 \label{eq:tn-feedback}
\end{equation}
If $|\delta|+\sqrt{b^2+\nu^2}<1$, then the origin is globally
exponentially stable uniformly over all such graphs, local dimensions,
and fixed shared maps with $F(0)=0$, $\operatorname{Lip}(F)\le1$,
in the stationary norm. The energy
$E_k=\|u^{k-1}\|_\pi^2+\|u^k\|_\pi^2$ contracts.
If $|\delta|+\sqrt{b^2+\nu^2}\ge1$, the map $F(x)=x$ has a
nondecaying orbit on every such graph and in every local dimension.
\end{corollary}
\begin{proof}
Take $A=bP$, so $\alpha=m=b$. The spectral inequality implies
$|\delta|+m<1$, and Theorem~\ref{thm:jas-exact} applies. The
extremal span is generated by $\one$ and $\chi$.
\end{proof}

For this specialization, the exact query expression becomes
\[
 R=(r-b)(a_x+a_y)+bQ,\qquad r=\sqrt{b^2+\nu^2},
\]
where
\begin{align*}
 a_x&=\|x\|_\pi^2-\|\mathcal F(x)\|_\pi^2,\\
 a_y&=\|y\|_\pi^2-\|\mathcal F(y)\|_\pi^2,\\
 Q&=\sum_{i,j}\pi_iP_{ij}
  [\|x_i-y_j\|^2-\|F(x_i)-F(y_j)\|^2].
\end{align*}
The anchor terms $a_x,a_y$ compare queries with zero; $Q$ retains
cross-node comparisons between successive updates of the same map.
Their explicit weights attain the exact region without semidefinite
optimization.
More precisely, in these forms replace the outputs by
$e_x=S(Lx-y)/\nu$ and $e_y=S(Ly-z)/\nu$, with $L=-\delta I+bP$.
A finite-history dissipation test seeks nonnegative weights
$\lambda_x,\lambda_y,\omega$ and $\varepsilon>0$ such that
\begin{equation}
 \begin{aligned}
 \|x\|_\pi^2-\|z\|_\pi^2
 &-\lambda_x a_x-\lambda_y a_y-\omega Q\\
 &\ge\varepsilon(\|x\|_\pi^2+\|y\|_\pi^2+\|z\|_\pi^2)
 \end{aligned}
 \label{eq:jas-three-supply-test}
\end{equation}
for every triple $(x,y,z)$. The preceding proof gives the explicit
feasible weights $\lambda_x=\lambda_y=r-b$ and $\omega=b$ throughout
the exact region. Outside it, an actual extremal linear trajectory
has all supplies zero and cannot satisfy strict dissipation.

\begin{proposition}
\label{prop:jas-history-necessity}
Fix a reversible stochastic bipartite network with gains
$\delta\ge0$, $b,\nu>0$, and $\delta+\sqrt{b^2+\nu^2}<1$.
If $\delta+b+\nu<1$, then $\|u\|_\pi^2$ strictly decreases for
every fixed shared map with $F(0)=0$, $\operatorname{Lip}(F)\le1$,
and every nonzero state. If $\delta+b+\nu\ge1$, no map-independent
real-valued function of the current state strictly decreases for
all these maps. One preceding squared norm suffices for common strict
history descent throughout $\delta+\sqrt{b^2+\nu^2}<1$.
\end{proposition}
\begin{proof}
The first claim follows from the one-step norm bound.
For the second, put $\tau=(1-\delta-b)/\nu\in(0,1]$,
$U=\col(\chi_i e_1)$, and
$F_\pm(v)=\pm\tau|v_1|e_1$. Direct substitution gives
$T_{F_+}(U)=-U$ and $T_{F_-}(-U)=U$.
A common strict current-state function would require opposite
strict inequalities between its values at $U$ and $-U$.
Corollary~\ref{cor:jas-markov} supplies the history decrease.
\end{proof}

\begin{remark}
\label{rem:common-state-fixed-map}
The opposing arrows use different fixed maps, each stable by
Corollary~\ref{cor:jas-markov}. They exclude a class-wide current-state
function. For a specified $F$, $\|u\|_\pi^2+\|T_Fu\|_\pi^2$
is a valid state energy. The history bound uses the same $F$
at successive updates; it does not cover arbitrary switching.
\end{remark}

To isolate the benefit of $Q$, compare \eqref{eq:jas-three-supply-test}
with its anchor-only restriction. The latter has exact feasibility
region $q=|\delta|+b+\nu<1$. Put $d=|\delta|+b$
and $L=-\delta I+bP$. Weighted Young's inequality gives
\[
 q^2\|x\|_\pi^2-\|y\|_\pi^2-q\nu a_x\ge0.
\]
For $q<1$, combine this bound with its shifted copy and take
$\lambda_x=\lambda_y=\nu(q+q^{-1})/2$, $\omega=0$, and
$\varepsilon=(1-q^2)/2$. Conversely, choose $Lx=\zeta d x$,
$y=\zeta qx$, $z=q^2x$, with $\zeta\in\{-1,1\}$.
The anchor terms vanish, so strict decay requires $q<1$.
Crossed queries enlarge the positive gain triangle to a quarter disk,
a factor of $\pi/2$ in area when $\delta=0$.

Cross-node inequalities apply to all nonexpansive vector maps.
This scope distinguishes the argument from the lifted slope class
in \cite{kharitenko2024exactness}. Our class includes $F(v)=J_2v$,
$J_2=\left[\begin{smallmatrix}0&-1\\1&0\end{smallmatrix}\right]$,
whose $[-1,1]$-slope transform $(I+J_2)(I-J_2)^{-1}=J_2$
fails cyclic monotonicity on $0,e_1,e_2$ with cyclic sum $1>0$.
Thus that result does not cover the full vector-map class here.

\subsection{Perron-amplitude balance is necessary for the full gain law}

\begin{theorem}
\label{thm:jas-perron-balance}
Let $B\ge0$ be irreducible, $\Pi$ positive diagonal,
$\Pi B=B^{\mathsf T}\Pi$, and $\rho_{\rm sp}(B)=1$.
Let $S=\diag(\chi_i)$ with $\chi_i\in\{-1,1\}$ and $SBS=-B$,
and choose $Bh=h$, $h>0$.
Suppose that, for every $b,\nu>0$ with $b^2+\nu^2<1$ and every
fixed shared map with $F(0)=0$, $\operatorname{Lip}(F)\le1$,
every trajectory of
\begin{equation}
 u^+=bBu-\nu S\mathcal F(u)
 \label{eq:jas-normalized-positive-model}
\end{equation}
converges to zero. Then each Perron-amplitude level satisfies
\begin{equation}
 \sum_{i:h_i=t}\pi_i\chi_i=0
 \quad\text{for every }t\in\{h_1,\ldots,h_n\}.
 \label{eq:jas-perron-level-balance}
\end{equation}
If $\sum_{i:h_i=t}\pi_i\chi_i\ne0$ for some $t$, a single bounded
smooth scalar map with $F(0)=0$, $\operatorname{Lip}(F)\le1$ produces
a nonzero equilibrium for positive gains with $b^2+\nu^2<1$.
Such gains exist with arbitrarily small $\nu>0$. The example embeds
in any local dimension by applying the scalar map to the first
coordinate and setting the remaining output coordinates to zero.
\end{theorem}
\begin{proof}
Work in dimension $p=1$. Define
$\mu_h=\sum_i\pi_i\chi_i h_i\delta^{\rm D}_{h_i}$,
where $\delta^{\rm D}_t$ is the unit point mass at $t$.
If one level is unbalanced, $\mu_h\ne0$. Choose a smooth compactly
supported bump $f$ around that level, avoiding zero and the other
levels. Write $\mathcal f(v)=\col(f(v_i))$ for its componentwise
lift. Its sign and scale can be chosen so that
\[
 f(0)=0,\quad \operatorname{Lip}(f)\le1,\qquad
 a_f:=\langle h,S\mathcal f(h)\rangle_\pi<0.
\]
For unknown $u,b$ and parameter $\nu$, impose the equilibrium
equation and normalization
\[
 G(u,b,\nu)=
 \begin{pmatrix}u-bBu+\nu S\mathcal f(u)\\
                 \langle h,u-h\rangle_\pi\end{pmatrix}=0.
\]
At $(h,1,0)$, its derivative in $(u,b)$ is
\[
 \begin{pmatrix}I-B&-h\\h^{\mathsf T}\Pi&0\end{pmatrix}.
\]
It is invertible because the Perron eigenvalue is simple and
$I-B$ is invertible on $h^\perp:=\{v:\langle h,v\rangle_\pi=0\}$.
The implicit function theorem gives exact branches $u(\nu),b(\nu)$
through $(h,1)$. Projecting the differentiated equilibrium equation
onto $h$ gives $b'(0)=a_f/\|h\|_\pi^2<0$.
For $c=-b'(0)>0$,
\[
 b(\nu)=1-c\nu+O(\nu^2),\qquad
 b(\nu)^2+\nu^2=1-2c\nu+O(\nu^2)<1
\]
for all sufficiently small $\nu>0$. The equilibrium remains close
to $h>0$ and is nonzero. Since each level value $t$ is positive,
$\mu_h=0$ is equivalent to \eqref{eq:jas-perron-level-balance}.
\end{proof}

Level balance is necessary for the full gain law. Does it also
support the two-norm history energy? The following balanced network
tests this energy family.

Put $v=(1,2)^{\mathsf T}$, $C=vv^{\mathsf T}/5$, and
\[
 B=\begin{pmatrix}0&C\\C&0\end{pmatrix},\quad
 S=\diag(1,1,-1,-1),\quad \Pi=I_4/4.
\]
Thus $\chi=\col(1,1,-1,-1)$.
This $B$ is symmetric and irreducible, with
$\rho_{\rm sp}(B)=1$ and $h=\col(v,v)$; every Perron level is balanced.
Table~\ref{tab:v3-balanced-queries} lists the trajectory states used below.

\begin{table}[!ht]
\caption{Exact trajectory states. Divide all listed coordinates by $10^5$.}
\label{tab:v3-balanced-queries}
\centering\scriptsize
\setlength{\tabcolsep}{1pt}
\begin{tabular}{@{}c|r|r|r@{}}
$i$ & $10^5x_i^{\mathsf T}$ & $10^5y_i^{\mathsf T}$ & $10^5z_i^{\mathsf T}$\\\hline
1 & $640{,}{-9138}{,}{-30718}$ & $-4191{,}{-14635}{,}26677$ & $-1994{,}{-13343}{,}{-29689}$\\
2 & $-5237{,}{-30746}{,}{-57203}$ & $-8455{,}{-26693}{,}54602$ & $-3960{,}{-28805}{,}{-58067}$\\
3 & $-379{,}{-8243}{,}29211$ & $3895{,}{-15416}{,}{-28422}$ & $2167{,}{-12792}{,}27995$\\
4 & $5413{,}{-29945}{,}53667$ & $7987{,}{-28397}{,}{-57994}$ & $4182{,}{-27826}{,}54602$
\end{tabular}
\end{table}

\begin{proposition}
\label{prop:v3-balanced-history}
For this $B,S$, take $b=49/50$ and $\nu=1989/10000$, so
$b^2+\nu^2=0.99996121<1$. There exists a fixed shared anchored,
bounded smooth strict contraction $F:\mathbb R^3\to\mathbb R^3$
such that every energy
$a\|u^{k-1}\|_\pi^2+c\|u^k\|_\pi^2$, $a,c>0$, increases on
one compatible trajectory $u^+=bBu-\nu S\mathcal F(u)$.
\end{proposition}
\begin{proof}
Let $x=\col(x_i)$, $y=\col(y_i)$, $z=\col(z_i)$ be given in
Table~\ref{tab:v3-balanced-queries}. On the nine-point set
$\mathcal Q=\{0,x_i,y_i:1\le i\le4\}$, prescribe $g(0)=0$ and
\[
 \begin{aligned}
 g(x_i)&=\nu^{-1}\chi_i\bigl(b\sum_jB_{ij}x_j-y_i\bigr),\\
 g(y_i)&=\nu^{-1}\chi_i\bigl(b\sum_jB_{ij}y_j-z_i\bigr).
 \end{aligned}
\]
Exact rational substitution in the 36 pairwise constraints gives
\[
 \min_{\substack{q,r\in\mathcal Q\\q\ne r}}
 \bigl(\|q-r\|^2-\|g(q)-g(r)\|^2\bigr)
 =\frac{94879801061}{9890302500000000}>0.
\]
Kirszbraun's theorem \cite{kirszbraun1934extension} extends $g$
with some Lipschitz constant $\kappa<1$. Project onto a large
output ball containing the prescribed values, mollify, and correct
the nine values with disjoint smooth bumps. The correction
derivatives tend to zero with the mollifier radius; choosing them
below $1-\kappa$ preserves strict contraction, boundedness, and
all prescribed values. The resulting $F$ gives $y=T_F(x)$, $z=T_F(y)$.
Exact arithmetic gives
\[
 \begin{aligned}
 \|y\|^2-\|x\|^2&=184621/625000000>0,\\
 \|z\|^2-\|y\|^2&=292781/10^9>0.
 \end{aligned}
\]
Since $\|\cdot\|_\pi^2=\|\cdot\|^2/4$, both weighted increments
are positive, proving the claim for all $a,c>0$.
\end{proof}

\begin{remark}
\label{rem:balance-necessity-and-energy}
Level balance is necessary for convergence over all admissible shared
maps and all $b,\nu>0$ with $b^2+\nu^2<1$. When balance fails,
Theorem~\ref{thm:jas-perron-balance} constructs counterexamples near
$(b,\nu)=(1,0)$, rather than at every fixed gain pair.
Proposition~\ref{prop:v3-balanced-history} excludes all positive
scalar-weighted two-norm history energies for one balanced coupling.
\end{remark}

For irreducible $A$ in \eqref{eq:jas-operator-structure},
nonnegativity forces bipartite support even for dense $S$.
Indeed, for $Ah=\alpha h$, $h>0$, set $g=Sh$.
Then $Ag=-\alpha g$ and $A|g|\ge\alpha|g|$.
A positive left Perron vector forces equality, hence $|g|=c h$.
Isometry gives $c=1$; writing $g_i=\chi_i h_i$, the triangle
equality forces every $A_{ij}>0$ to join opposite signs.
\section{Distributed estimation and optimization}

\subsection{Complementary nonconvex costs at an unknown optimizer}

The costs below have opposite nonlinear parts on the two graph colors.
Their stationary-weighted aggregate is strongly convex, while a local gradient iteration
may repel the common optimizer. The theorem gives stabilizing gains
using local gradients and neighbor estimates, without requiring the
optimizer.

\begin{theorem}
\label{thm:v2-nonconvex-complementary-optimization}
Let $P$ be the row-normalized adjacency of a fixed connected weighted
undirected bipartite graph, with coloring $\chi$ and stationary
weights $\pi$. Let $c,s>0$ and let $h:\mathbb R^p\to\mathbb R$ be
continuously differentiable with $\operatorname{Lip}(\nabla h)\le s$.
For local data $d_i\in\mathbb R^p$, assign
\[
 f_i(x)=\tfrac c2\|x\|^2+\chi_i h(x)-d_i^{\mathsf T}x,
\]
and suppose a common point $x^\star$ satisfies
$d_i=cx^\star+\chi_i\nabla h(x^\star)$ for every $i$.
Let $x=\col(x_i)$ stack local iterates $x_i\in\mathbb R^p$.
For $\beta,\gamma>0$, consider
\[
 x^+=[(1-\gamma\beta)I+\gamma\beta P]x
                         -\gamma(\nabla f_i(x_i))_i.
\]
If
\begin{equation}
 c(c+2\beta)>s^2,\qquad
 0<\gamma<\frac{2}{c+\beta+\sqrt{\beta^2+s^2}},
 \label{eq:v2-coupling-and-step}
\end{equation}
then the iteration converges uniformly globally R-linearly to
$\one\otimes x^\star$ over all such graphs, dimensions, functions
$h$, consistent data, and initial states. Its two-norm error energy
contracts. If either inequality fails, this whole-class guarantee
fails. For $s>c$, the sharp coupling threshold is
$\beta_{\rm crit}=(s^2-c^2)/(2c)$, with strict inequality.
\end{theorem}
\begin{proof}
Put $u_i=x_i-x^\star$, $F(u)=[\nabla h(x^\star+u)-\nabla h(x^\star)]/s$,
$a=c+\beta$, and $R=\sqrt{\beta^2+s^2}$.
The shifted recursion has $\delta=\gamma a-1$, $b=\gamma\beta$,
and $\nu=\gamma s$. Corollary~\ref{cor:jas-markov} applies.
The inequality $|\gamma a-1|+\gamma R<1$ is equivalent to
$a>R$ and $\gamma<2/(a+R)$, yielding \eqref{eq:v2-coupling-and-step}.
For necessity, take $h(x)=s\|x\|^2/2$ and $d_i=x^\star=0$.
On the consensus--color subspace the eigenvalues are
$1-\gamma(a\pm R)$. If $a\le R$, one has modulus at least one;
if $\gamma\ge2/(a+R)$, the other does. These actual linear members
disprove the whole-class guarantee. The admissible mixing is
nonnegative since $\gamma\beta<2\beta/(a+R)<1$.
\end{proof}

\begin{remark}
\label{rem:optimization-consistency-and-gains}
The data identity is equivalent to $\nabla f_i(x^\star)=0$ for every
$i$, as required by a consensus fixed point. For $\xi\in\mathbb R^p$,
$\sum_i\pi_i f_i(\xi)=c\|\xi-x^\star\|^2/2+\mathrm{const}$,
while $s>c$ permits nonconvex local costs with $x^\star$ a local
maximum of one type. The gain bounds are necessary and sufficient
for the uniform whole-class guarantee; particular costs may converge
outside them. Arbitrary private affine terms can produce nonconsensus
equilibria even with a strongly convex aggregate
\cite{yuan2016dgd,larsson2025dgd}; EXTRA addresses exact consensus
optimization \cite{shi2015extra}. Common centering preserves the
shared map \cite{simpson2019eid}.
\end{remark}

\subsection{A distributed observer from complementary range geometry}
Consider an unknown stationary target
$\theta\in\mathbb R^p$ with $\|\theta\|\le R$, where $R>0$ is known.
Two processors measure noiseless squared ranges to anchors
$-a e_j$ and $+a e_j$, respectively, where $a>0$ and $e_j$ is the
$j$th coordinate vector:
\begin{equation}\label{eq:range_measurements}
 q_{+,j}=\|\theta+a e_j\|^2,\qquad
 q_{-,j}=\|\theta-a e_j\|^2.
\end{equation}
Set $q_\pm=\col(q_{\pm,j})_{j=1}^p$.
The locally computed vectors $d_+=q_+-a^2\one_p$ and
$d_-=a^2\one_p-q_-$ obey
\begin{equation}\label{eq:range_complementarity}
 d_\pm=2a\theta\pm\|\theta\|^2\one_p.
\end{equation}
Each array lies in the hyperplane $\one_p^\top x=\mp a$;
reflection preserves its ranges. If $R>a/\sqrt p$, the search ball
contains distinct targets with identical local measurements, so one
array cannot identify every target. Collecting both raw vectors gives
closed-form fusion $\theta=(d_++d_-)/(4a)$.

Our observer retains local measurements and exchanges estimates.
Using the known radius, define its bounded innovation
$\phi_R(z)=\psi_R(z)\one_p$ by
\begin{equation}\label{eq:range_saturated_radius}
 \psi_R(z)=
 \begin{cases}
  \|z\|^2,&\|z\|\le R,\\
  2R\|z\|-R^2,&R<\|z\|<2R,\\
  3R^2,&\|z\|\ge2R,
 \end{cases}
\end{equation}
The profile is globally $2R$-Lipschitz, so
$\operatorname{Lip}(\phi_R)=2R\sqrt p=:s$. It matches the physical
squared norm on the target ball; the extension specifies the observer
outside that ball.

For the two processors, take $P=\left[\begin{smallmatrix}0&1\\1&0\end{smallmatrix}\right]$
and $\chi=\col(1,-1)$. Let $z_i\in\mathbb R^p$ be processor $i$'s
estimate and set $z=\col(z_i)$. For gains $\beta,\gamma>0$, the recursion is
\begin{equation}\label{eq:range_observer}
 z_i^+=(1-\gamma\beta)z_i+\gamma\beta\sum_jP_{ij}z_j
       -\gamma\bigl(2a z_i+\chi_i\phi_R(z_i)-d_i\bigr),
\end{equation}
where $d_i=d_{\chi_i}$. The same recursion applies on any fixed weighted
bipartite graph when processors of each color hold the corresponding
array. The observations are consistent and stationary.

\begin{proposition}
\label{prop:range-observer}
Fix $a,R>0$ and a connected weighted undirected bipartite graph,
with row-normalized adjacency $P$ and coloring $\chi$.
Let the stationary target satisfy $\|\theta\|\le R$ and let
$d_i=2a\theta+\chi_i\|\theta\|^2\one_p$.
For $\beta,\gamma>0$, the observer \eqref{eq:range_observer}
converges globally R-linearly to $z_i=\theta$, uniformly over the
whole target ball, if and only if
\begin{equation}\label{eq:range_observer_region}
 a(a+\beta)>pR^2,\qquad
 0<\gamma<\frac{2}{2a+\beta+\sqrt{\beta^2+4pR^2}}.
\end{equation}
The rate constants are independent of $\theta$ and the initial estimates.
\end{proposition}
\begin{proof}
Put $u_i=z_i-\theta$. Since $\psi_R(\theta)=\|\theta\|^2$, the fixed map
\[
 F_\theta(u)=\frac{\phi_R(\theta+u)-\phi_R(\theta)}s
\]
vanishes at zero and is nonexpansive. The shifted recursion has
$\delta=\gamma(2a+\beta)-1$, $b=\gamma\beta$, and $\nu=\gamma s$.
Corollary~\ref{cor:jas-markov} gives uniform global R-linear convergence
when $|\delta|+\sqrt{b^2+\nu^2}<1$; this inequality is equivalent to
\eqref{eq:range_observer_region}.

For necessity within this particular measurement family, choose
$v=\one_p/\sqrt p$ and $\theta=Rv$. The extension in
\eqref{eq:range_saturated_radius} is differentiable at this target and
\[
 D\phi_R(\theta)=2\one_p\theta^\top=s vv^\top.
\]
The Jacobian of \eqref{eq:range_observer}, restricted to the invariant
span of $\one\otimes v$ and $\chi\otimes v$, has eigenvalues
\[
 1-\gamma\bigl(2a+\beta\pm\sqrt{\beta^2+s^2}\bigr).
\]
Both have modulus below one if and only if
\eqref{eq:range_observer_region} holds. If the stated uniform R-linear
estimate held, then, writing $J$ for this Jacobian, differentiation
of its $k$-step bound would give $\|J^k\|_\pi\le C\rho^k$. An eigenvalue of modulus at least
one contradicts that bound.
\end{proof}

\begin{remark}
\label{rem:observer-uniform-necessity}
For a prescribed target, \eqref{eq:range_observer_region} is sufficient.
Necessity for a uniform whole-ball R-linear guarantee uses
$\theta=R\one_p/\sqrt p$. At equality, the Jacobian argument excludes
this R-linear estimate without deciding asymptotic convergence.
The critical coupling $\beta_{\rm crit}:=pR^2/a-a$ is strictly positive
exactly when $R>a/\sqrt p$, the regime of private-array geometric
ambiguity. Write $\gamma_Q(\beta):=2/(2a+\beta+\sqrt{\beta^2+4pR^2})$
for the stepsize boundary in \eqref{eq:range_observer_region}.
\end{remark}

Under \eqref{eq:range_observer_region}, transformed measurement errors
$\eta^k=\col(\eta_i^k)$ enter as $w^k=\gamma\eta^k$.
Equation~\eqref{eq:jas-additive-error-bound} gives ultimate error at most
$\gamma(q+1)\limsup_k\|\eta^k\|_\pi/(1-\vartheta)$, with the
observer's gain-dependent constants; vanishing errors preserve convergence.

In one dimension this observer is also the gradient iteration above:
take $c=2a$ and $h'(x)=\psi_R(x)$.
The bounded innovation makes $h$ grow at most linearly, so both
$f_\pm(x)=ax^2\pm h(x)-d_\pm x$ are coercive.
For a target $\theta\in(a,R)$, the negative-color cost has
$f_-''(\theta)=2(a-\theta)<0$. Thus private range data give a
common optimizer that repels one coercive local objective.

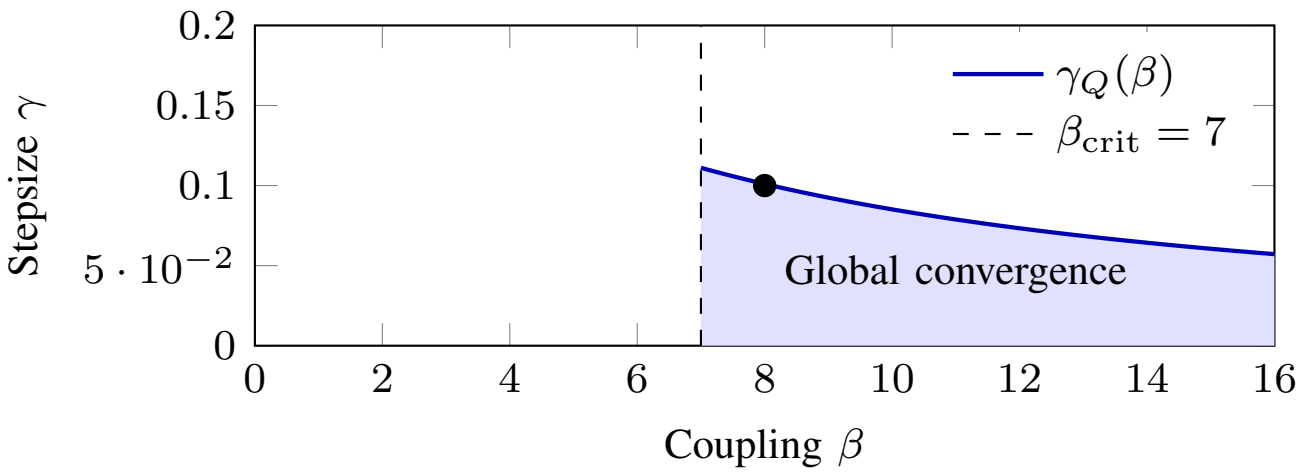
\begin{figure}[t]
\centering
\begin{tikzpicture}
\begin{axis}[width=0.94\columnwidth,height=3.7cm,
 xmin=0,xmax=16,ymin=0,ymax=.2,
 xlabel={Coupling $\beta$},ylabel={Stepsize $\gamma$},
 tick label style={font=\footnotesize},label style={font=\footnotesize},
 legend style={font=\footnotesize,draw=none,fill=white,
 at={(.98,.98)},anchor=north east},legend cell align=left]
\addplot[fill=blue!12,draw=none,domain=7:16,samples=80,forget plot]
 {2/(2+x+sqrt(x*x+32))}\closedcycle;
\addplot[blue!70!black,thick,domain=7:16,samples=80]
 {2/(2+x+sqrt(x*x+32))};
\addlegendentry{$\gamma_Q(\beta)$}
\addplot[black,dashed] coordinates {(7,0) (7,.2)};
\addlegendentry{$\beta_{\rm crit}=7$}
\addplot[only marks,mark=*,black,forget plot] coordinates {(8,.1)};
\node[font=\footnotesize] at (axis cs:11,.045) {Global convergence};
\end{axis}
\end{tikzpicture}
\caption{Exact uniform gain region for the range observer with
$p=2$, $a=1$, $R=2$. Both boundary inequalities are strict.
The marked point is used in the private-range example.}
\label{fig:v2-coupling-region}
\end{figure}

\section{Numerical examples}
\label{sec:tn-numerical-examples}

Here $V_k$ denotes the weighted squared error from the desired
equilibrium and $E_k=V_{k-1}+V_k$ for $k\ge1$; their metrics are
specified in each example.

\begin{figure*}[t]
\centering
\includegraphics[width=\textwidth]{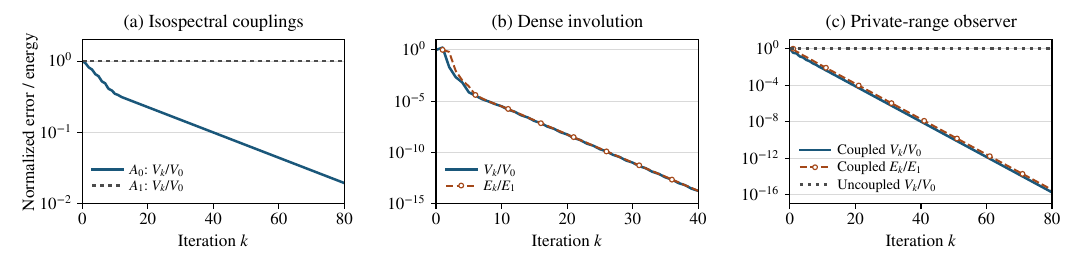}
\caption{Trajectories computed by iterating the three examples in
90-digit arithmetic. (a) The two isospectral couplings have different
nonlinear trajectories from the same initial state. (b) The squared
norm $V_k$ grows at the first step, while the history energy
$E_k=V_{k-1}+V_k$ decreases from $k=1$. (c) With simulated noiseless
ranges, the coupled estimates approach the target. The uncoupled estimates
stay at their initial reflected solutions.}
\label{fig:jas-three-numerical-examples}
\end{figure*}

\subsection{Isospectral couplings with different attractors}

Use $A_0,A_1$ from \eqref{eq:jas-motivating-pair}, $\nu=3/5$,
and the piecewise affine map \eqref{eq:jas-monotone-counter-map}
before smoothing. Both networks start at $u^0=(1,1/2)^{\mathsf T}$.
Writing $V_k=\|u^k\|_{\pi_j}^2$ for network $j$, $A_1$ remains
at its nonzero equilibrium, whereas $A_0$ converges to zero.
At iteration 80, $V_{80}/V_0\simeq0.01954045$ for $A_0$ and
$V_{80}/V_0=1$ exactly for $A_1$.
Figure~\ref{fig:jas-three-numerical-examples}(a) compares the
trajectories under their identical linear feedback margins.

\subsection{Unequal row sums and a dense feedback involution}

For a model outside stochastic normalization, take $\Pi=I_4/4$,
$v=(3,4)^{\mathsf T}/5$, and
\begin{equation}
 \begin{aligned}
 A&=\tfrac12\begin{pmatrix}0&vv^{\mathsf T}\\vv^{\mathsf T}&0\end{pmatrix},\\
 S&=\tfrac1{125}
 \begin{pmatrix}
 93&24&64&-48\\24&107&-48&36\\
 64&-48&-93&-24\\-48&36&-24&-107
 \end{pmatrix}.
 \end{aligned}
 \label{eq:jas-dense-example}
\end{equation}
These matrices satisfy \eqref{eq:jas-operator-structure} exactly,
with $\alpha=1/2$ and $m=14/25$. Set $\delta=1/10$, $\nu=7/10$,
and use shared $F(t)=|t|$, with
$\mathcal F(Se_1)\ne S\mathcal F(e_1)$.
Nevertheless, $|\delta|+m=0.66<1$ and
$|\delta|+r_A\simeq0.96023<1$. The direct norm sum is $1.3>1$.
Starting at $u^0=(1,1,-1,-1)^{\mathsf T}$, let
$V_k=\|u^k\|^2/4$. Exact arithmetic gives
\begin{align*}
 \frac{V_1}{V_0}&=\frac{41697}{25000}=1.66788,\\
 \frac{V_2}{V_0}&=\frac{267761}{12500000}=0.02142088.
\end{align*}
Thus the norm increases during the first update but decreases
over the pair. With $E_k=V_{k-1}+V_k$, the largest observed
$E_{k+1}/E_k$ in 80 updates is below $0.634$
[Fig.~\ref{fig:jas-three-numerical-examples}(b)].

\subsection{Communication resolves two wrong range solutions}

Set $p=2$, $a=1$, $R=2$, and
$\theta=(1/2,-1/2)^\top$. The two processors receive only
$q_+=(5/2,1/2)^\top$ and $q_-=(1/2,5/2)^\top$, respectively.
Their initial estimates
\[
 z_+^0=(-1/2,-3/2)^\top,\qquad
 z_-^0=(3/2,1/2)^\top
\]
are the incorrect reflected solutions of their own range arrays and
lie inside the search ball. With $\beta=0$, both innovations vanish,
and these incorrect estimates remain fixed for every stepsize.
With $\beta=8$ and $\gamma=1/10$, the exact region holds:
\[
 \beta_{\rm crit}=7,\qquad
 \gamma_Q=5-2\sqrt6\simeq0.1010205,
\]
and the core parameters are
$\delta=0$, $b=4/5$, $\nu=2\sqrt2/5$, and
$\sqrt{b^2+\nu^2}=2\sqrt6/5<1$.
Writing $V_k=\tfrac12\sum_{i\in\{+,-\}}\|z_i^k-\theta\|^2$ and
$E_k=V_{k-1}+V_k$, independent 90-digit iteration gives
$V_{40}/V_0\simeq1.03\times10^{-8}$ and
$V_{80}/V_0\simeq1.82\times10^{-16}$; every recorded $E_{k+1}/E_k$
for $1\le k\le80$ is below $0.677$
[Fig.~\ref{fig:jas-three-numerical-examples}(c)]. The direct norm condition
$|\gamma(2a+\beta)-1|+\gamma(\beta+4\sqrt2)<1$ admits no
positive $\beta,\gamma$, since $4\sqrt2>2$. The exact analysis
therefore permits this design even when that sufficient test
returns an empty region. The whole-ball necessity uses
the distinct admissible target $(\sqrt2,\sqrt2)^\top$. For example,
$\beta=6$ and $\gamma=1/10$ give the Jacobian eigenvalue
$(1+\sqrt{17})/5>1$ at that target.

\noindent\begin{minipage}{\columnwidth}
\section{Conclusion}

Shared-map relations make the linear stability boundary exact under
the stated structural conditions. A common energy sums two consecutive
weighted squared norms; Perron-scale compatibility removes the row-sum
restriction for irreducible coupling. Applications give sharp gains
for complementary nonconvex optimization. The range observer converges
from arbitrary initial estimates uniformly over the known target ball.
\end{minipage}

\end{document}